\documentclass{amsart}

\usepackage[latin1]{inputenc}
\usepackage[english]{babel}
\usepackage{indentfirst}
\usepackage{amssymb}
\usepackage{amsthm}
\usepackage{xcolor}
\usepackage[all]{xy}

\newcommand{\N}{\mathbb{N}}

\newcommand{\sub}{\subseteq}

\def\epsilon{\varepsilon}

\newtheorem{theo}{Theorem}[section]
\newtheorem{lem}[theo]{Lemma}
\newtheorem{pro}[theo]{Proposition}
\newtheorem{cor}[theo]{Corollary}
\newtheorem{defi}[theo]{Definition}
\newtheorem{rem}[theo]{Remark}
\newtheorem{exa}[theo]{Example}
\newtheorem{question}{Question}

\numberwithin{equation}{section}

\title[Relatively weakly sequentially complete sets\dots]{Relatively weakly sequentially complete sets and the DFJP factorization}

\author{Jos\'{e} Rodr\'{i}guez}

\address{Dpto. de Matem\'{a}ticas\\E.T.S. de Ingenier\'{i}a Agron\'{o}mica y de Montes y Biotecnolog\'{i}a\\
Universidad de Castilla-La Mancha\\ 02071 Albacete\\ Spain} 
\email{jose.rodriguezruiz@uclm.es}



\begin{document}

\begin{abstract}
Let $X$ be a Banach space. A set $D \subseteq X$ is said to be relatively weakly sequentially complete 
if every weakly Cauchy sequence in~$D$ is weakly convergent. A set $D \subseteq X$ is said to be WUC-complete if 
every weakly unconditionally convergent 
series with all its terms in~$D$ is unconditionally convergent. Motivated by potential applications to the
Davis--Figiel--Johnson--Pe{\l}czy\'nski (DFJP) factorization, Neidinger asked whether these properties are stable
under almost absorption. More precisely, let $C$ and $D$ be subsets of~$X$ such that for every $\epsilon>0$ there is $t>0$
such that $C \subseteq t D+\epsilon B_X$. Is $C$ relatively weakly sequentially complete (resp., WUC-complete)
provided that $D$ is? We show that both questions have a negative answer. For WUC-completeness the answer is positive if $D$ is balanced.
As a consequence, we prove that the DFJP space associated to a bounded, absolutely convex, and WUC-complete set contains no isomorphic copy of~$c_0$.  
\end{abstract}

\maketitle

\section{Introduction}

Given a bounded and absolutely convex (non-empty) subset $W$ of a Banach space~$X$, 
the celebrated Davis--Figiel--Johnson--Pe{\l}czy\'nski (hereafter DFJP) factorization~\cite{dav-alt} produces
a Banach space $X_W$ and an operator $J_W:X_W \to X$ with striking properties. When applied to
the set $W=T(B_Z)$ for some operator $T:Z \to X$ from a Banach space~$Z$ to~$X$, it allows to factor~$T$ as
\begin{equation*}
	\xymatrix@R=3pc@C=3pc{Z
	\ar[r]^{T} \ar[d]_{\tilde{T}} & X\\
	X_W  \ar@{->}[ur]_{J_W}  & \\
	}
\end{equation*}
where $\tilde{T}$ is an operator. In the seminal paper~\cite{dav-alt} it was proved that $X_W$ is reflexive whenever $W$ is 
relatively weakly compact, so every weakly compact operator factors through a reflexive Banach space. This is just an example of 
several results devoted to obtaining properties of the Banach space~$X_W$ from properties of the set~$W$ (see, e.g., \cite[Sections~5.2 and~5.3]{gon-abe}). 
A common strategy in those results is to show that a certain property of subsets of a Banach space, say~$\mathcal P$, satisfies the following two stability conditions:
\begin{enumerate}
\item[(a)] If $T:Y \to X$ is a Tauberian operator from a Banach space~$Y$ to~$X$, then a bounded set $E \sub Y$ has~$\mathcal P$ whenever 
$T(E)$ has~$\mathcal{P}$.
\item[(b)] If $D \sub X$ has~$\mathcal P$ and {\em almost absorbs} $C \sub X$ (i.e.,  
for every $\epsilon>0$ there is $t>0$ such that $C \subseteq t D+\epsilon B_X$), then $C$ has~$\mathcal P$.
\end{enumerate}
The reason for this approach is that, in the DFJP factorization, the operator  $J_W$ is Tauberian and $W$ almost absorbs 
the set $J_W(B_{X_W})$
(see Section~\ref{section:preliminaries}). For instance, the property of being relatively weakly compact
satisfies both conditions (a) and~(b) (see, e.g., \cite[Corollary~2.2.5]{gon-abe} and \cite[Lemma~13.32]{fab-ultimo}).

In his Ph.D. dissertation, R.~D.~Neidinger~\cite{nei-2} (see also~\cite{nei}) worked around this circle of ideas and, in particular, considered the following concepts:

\begin{defi}\label{defi:RWSC}
Let $X$ be a Banach space. A set $D \sub X$ is said to be 
\begin{enumerate}
\item[(i)] {\em relatively weakly sequentially complete}
if every weakly Cauchy sequence in~$D$ is weakly convergent;
\item[(ii)] {\em WUC-complete} if every weakly unconditionally convergent series with all its terms in~$D$ is unconditionally convergent. 
\end{enumerate}
\end{defi}

These are localized versions of well known Banach space properties. Indeed, a Banach space $X$ is weakly sequentially complete if and only if $B_X$ is 
relatively weakly sequentially complete, while $X$ contains no isomorphic copy of~$c_0$ if and only if $B_X$ is WUC-complete, thanks to the 
Bessaga--Pe{\l}czy\'nski theorem (see, e.g., \cite[Theorem~2.4.11]{alb-kal}). It was pointed out in~\cite{nei-2} 
(cf. Section~\ref{section:preliminaries})
that both properties satisfy the stability condition~(a) above. However, the following questions were left open 
(see \cite[pp.~111-112 and p.~140]{nei-2} and~\cite[p.~120]{nei}): 

\begin{question}\label{question:Neidinger1}
Let $X$ be a Banach space. Let $C$ and $D$ be subsets of~$X$ such that $D$ almost absorbs~$C$. 
Is $C$ relatively weakly sequentially complete (resp., WUC-complete)
provided that $D$ is relatively weakly sequentially complete (resp., WUC-complete)?
\end{question}

\begin{question}\label{question:Neidinger2}
Let $X$ be a Banach space and let $W \sub X$ be a bounded, absolutely convex, and relatively weakly sequentially complete (non-empty) set.
Is the DFJP space $X_W$ weakly sequentially complete?
\end{question}

\begin{question}\label{question:Neidinger3}
Let $X$ be a Banach space and let $W \sub X$ be a bounded, absolutely convex, and WUC-complete (non-empty) set.
Does the DFJP space $X_W$ contain no isomorphic copy of~$c_0$?
\end{question}

In this paper we address these questions. It turns out that, in general, Question~\ref{question:Neidinger1} has a negative answer for both properties. 
In fact, for relative weak sequential completeness the counterexample
can be constructed via the DFJP factorization, thus answering~Question~\ref{question:Neidinger2} in the negative as well. However, this cannot be done for WUC-completeness, because the answer to Question~\ref{question:Neidinger3} is affirmative.

The paper is organized as follows. Section~\ref{section:preliminaries} introduces basic terminology 
and contains some preliminaries on the DFJP factorization. Section~\ref{section:RWSC} deals with
our main result on relative weak sequential completeness (Theorem~\ref{theo:RWSC-general}), which answers in the negative 
the first part of Question~\ref{question:Neidinger1} and Question~\ref{question:Neidinger2}.
The counterexample can be constructed in the space $c_0\oplus_\infty \ell_1$. Section~\ref{section:WUC}
contains an elementary counterexample to Question~\ref{question:Neidinger1} for WUC-completeness (Example~\ref{exa:WUC-c0})
as well as the affimative answer to Question~\ref{question:Neidinger3}, see Theorem~\ref{theo:WUC-DFJP}. A 
key point to obtain it is the fact that a set $C$ of a Banach space~$X$ is WUC-complete whenever there is a {\em balanced}
and WUC-complete set $D\sub X$ which almost absorbs~$C$ (Theorem~\ref{theo:balanced}).
Finally, Section~\ref{section:remarks} presents some remarks on the stability of relative weak sequential completeness
and WUC-completeness under convex hulls and balanced hulls.

\section{Terminology and preliminaries}\label{section:preliminaries}

We write $\mathbb N=\{1,2,\dots\}$.  
The norm of a Banach space~$X$ is denoted by $\|\cdot\|_X$ or simply $\|\cdot\|$. The closed unit ball of~$X$
is $B_X:=\{x\in X:\|x\|_X\leq 1\}$. The dual of~$X$ is denoted by~$X^*$.
A norm closed linear subspace of~$X$ is called a {\em subspace}. 
An {\em operator} is a linear continuous map $T: Y \to X$ between Banach spaces; it is called {\em Tauberian}
if $(T^{**})^{-1}(X)=Y$, where $T^{**}:Y^{**}\to X^{**}$ is the biadjoint of~$T$.
A series $\sum_{n\in \N}x_n$ in~$X$ is called {\em weakly unconditionally convergent} if
$\sum_{n\in \N}|x^*(x_n)|<\infty$ for all $x^*\in X^*$.

\subsection{A result on Tauberian operators}

For the sake of completeness, we include here an unpublished result of Neidinger (see \cite[pp. 88--90, Propositions~28 and~30]{nei-2}) which implies
the stability condition~(a) in the introduction for relative weak sequential completeness and WUC-completeness (for non necessarily bounded sets):

\begin{theo}[Neidinger]\label{theo:Neidinger}
Let $X$ and $Y$ be Banach spaces, let $T:Y \to X$ be a Tauberian operator and let $E \sub Y$.
\begin{enumerate}
\item[(i)] If $T(E)$ is relatively weakly sequentially complete, then so is~$E$.
\item[(ii)] If $T(E)$ is WUC-complete, then so is~$E$. 
\end{enumerate} 
\end{theo}
\begin{proof} We begin by proving the following:

{\em Fact. If $(y_n)_{n\in \N}$ is a weakly Cauchy sequence in~$Y$ and $(T(y_n))_{n\in \N}$ is weakly convergent in~$X$, then $(y_n)_{n\in \N}$
is weakly convergent in~$Y$.}

Indeed, the sequence $(y_n)_{n\in \N}$ is weak$^*$-convergent in~$Y^{**}$. Let $y^{**} \in Y^{**}$ be its weak$^*$-limit.
Let $x\in X$ be the weak limit of $(T(y_n))_{n\in \N}$. Since $T^{**}:Y^{**}\to X^{**}$ is weak$^*$-weak$^*$-continuous, we have
$$
	T^{**}(y^{**})=\text{weak$^*$-}\lim_{n\to \infty} T^{**}(y_n)=\text{weak$^*$-}\lim_{n\to \infty} T(y_n) = \text{weak-}\lim_{n\to \infty} T(y_n)=x.
$$
Therefore $y^{**}\in (T^{**})^{-1}(X)=Y$ (because $T$ is Tauberian). It follows that $(y_n)_{n\in \N}$ is weakly convergent in~$Y$.

(i) Let $(y_n)_{n\in \N}$ be a weakly Cauchy sequence in~$E$. Then
the sequence $(T(y_n))_{n\in \N}$ is weakly Cauchy in~$X$ and all its terms belong to the relatively weakly sequentially complete set $T(E)$.
Therefore $(T(y_n))_{n\in \N}$ is weakly convergent in~$X$. An appeal to the previous {\em Fact} 
ensures that $(y_n)_{n\in \N}$ is weakly convergent in~$Y$.

(ii) Let $\sum_{n\in \N} z_n$ be a weakly unconditionally convergent series such that $z_n\in E$ for all $n\in \N$. By the Orlicz-Pettis theorem
(see, e.g., \cite[Theorem~2.4.14]{alb-kal}), in order to prove that $\sum_{n\in \N} z_n$ is unconditionally convergent it suffices to show that for every strictly
increasing sequence $(n_k)_{k\in \N}$ in~$\N$ the series $\sum_{k\in \N} z_{n_k}$ is weakly convergent in~$Y$. Fix such a sequence $(n_k)_{k\in \N}$
and, for each $m\in \N$, set 
$$
	y_m:=\sum_{k=1}^m z_{n_k}.
$$ 
Since $\sum_{n\in \N} z_n$ is weakly unconditionally convergent, the same holds
for $\sum_{k\in \N} z_{n_k}$ and so the sequence $(y_m)_{m\in \N}$ is weakly Cauchy in~$Y$. 
Since the series $\sum_{k\in \N}T(z_{n_k})$ is weakly unconditionally convergent in~$X$ and all its terms belong to the WUC-complete set~$T(E)$,
it is unconditionally convergent. Hence the sequence of its partial sums $(T(y_m))_{m\in \N}=(\sum_{k=1}^m T(z_{n_k}))_{m\in \N}$ is norm convergent in~$X$.
From the previous {\em Fact} it follows that $(y_m)_{m\in \N}$ is weakly convergent in~$Y$,
that is, the series $\sum_{k\in \N} z_{n_k}$ is weakly convergent in~$Y$.
\end{proof}

\subsection{The DFJP factorization}

Here we recall the basics of the DFJP factorization (see, e.g., 
\cite[Theorem~5.37]{ali-bur} or \cite[Chapter~5, \S4]{die3}).

Let $X$ be a Banach space and let $W \sub X$ be a bounded and absolutely convex (non empty) set. For each $n\in \N$, define 
\[
	W_n:=2^n W+2^{-n} B_X
\]
(which is also bounded and absolutely convex) and denote by $\|\cdot\|_n$ its Minkowski functional, that is,
$$
	\|x\|_{W,n}:=\inf\{t>0: x\in t W_n\}
	\quad
	\text{for all $x\in X$.}
$$
Then 
$$
	X_W:=\left\{x\in X: \ \sum_{n\in \N} \|x\|_{W,n}^2 <\infty\right\}
$$
is a Banach space equipped with the norm 
$$
	\|x\|_{X_W}:=\sqrt{\sum_{n\in \N} \|x\|_{W,n}^2}.
$$
Moreover, the identity map 
$$
	J_{W}: X_W \to X
$$ 
is a Tauberian operator such that
$$
	W \sub J_{W}(B_{X_W})
	\quad
	\text{and}
	\quad
	\text{$W$ almost absorbs $J_{W}(B_{X_W})$}.
$$

\section{Relatively weakly sequentially complete sets}\label{section:RWSC}

This section is devoted to proving the following result, which answers in the negative
Question~\ref{question:Neidinger1} (for relative weak sequential completeness)
and Question~\ref{question:Neidinger2}.

\begin{theo}\label{theo:RWSC-general}
Let $Z$ be a separable Banach space which is not weakly sequentially complete and consider the Banach space $X:=Z\oplus_\infty \ell_1$. Then there exist 
two closed, absolutely convex sets $C,W\sub B_X$ such that:
\begin{enumerate}
\item[(i)] $C$ is not relatively weakly sequentially complete.
\item[(ii)] $W$ is relatively weakly sequentially complete.
\item[(iii)] $W$ almost absorbs~$C$. 
\item[(iv)] The DFJP space $X_W$ contains an isomorphic copy of~$Z$.
\end{enumerate}
\end{theo}
\begin{proof} Let $Y:=\ell_1(\ell_1)$. We will work in the space 
$$
	X:=Z\oplus_\infty Y
$$
which is isometrically isomorphic to $Z\oplus_\infty \ell_1$
(via the canonical identification associated with a bijection between $\N\times \N$ and~$\N$). 
We divide the proof into several steps.

\smallskip
{\sc Step~1}. \emph{Construction of the sets $C$ and $W$.} 
Clearly, the set
$$
	C:=B_Z\times\{0\} \sub B_X
$$
is closed and absolutely convex. Moreover,
$C$ is not relatively weakly sequentially complete. Indeed, since $Z$ is not weakly sequentially complete, 
there is a weakly Cauchy sequence $(z_k)_{k\in \N}$
in~$B_Z$ which does not converge weakly in~$Z$. Then $((z_k,0))_{k\in \N}$ is a weakly Cauchy sequence in~$C$ 
which does not converge weakly in~$X$. Hence, $C$ is not relatively weakly sequentially complete.

Since $Z$ is separable, there is an operator $Q:\ell_1 \to Z$ such that
\begin{equation}\label{eqn:Q}
	Q(B_{\ell_1})=B_Z
\end{equation}
(see, e.g., \cite[Theorem~5.1]{fab-ultimo}). In particular, $\|Q\|=1$.

For each $\boldsymbol\lambda=(\lambda^{(n)})_{n\in \N}\in Y$, the series
$\sum_{n\in \N}\frac{n}{2^n}Q(\lambda^{(n)})$
is absolutely convergent in~$Z$, with
$$
	\left\|\sum_{n\in \N}\frac{n}{2^n}Q(\lambda^{(n)})\right\|_Z
	\leq
	\sum_{n\in \N}\frac{n}{2^n}\|Q(\lambda^{(n)})\|_Z
	\leq
	\sum_{n\in \N}\frac{n}{2^n}\|\lambda^{(n)}\|_{\ell_1} \leq \frac{1}{2}
	\|\boldsymbol\lambda\|_{Y}.
$$
Hence, the formula
$$
	R_1(\boldsymbol\lambda):=\sum_{n\in \N}\frac{n}{2^n}Q(\lambda^{(n)})
$$
defines an operator $R_1: Y \to Z$ with $\|R_1\|\leq \frac{1}{2}$. It is also easy to check that the formula
$$
	R_2(\boldsymbol\lambda):=\big(4^{-n} \lambda^{(n)}\big)_{n\in \N}
$$
defines an operator $R_2: Y \to Y$ with $\|R_2\|\leq \frac{1}{4}$. 

Now, the map $R: Y \to X$
given by
\[
 R(\boldsymbol\lambda)=\big(R_1(\boldsymbol\lambda),R_2(\boldsymbol\lambda)\big)=
 \left(
 \sum_{n\in \N}\frac{n}{2^{n}}Q(\lambda^{(n)}),
 \ (4^{-n}\lambda^{(n)})_{n\in \N}
 \right)
\]
is an operator with $\|R\|=\max\{\|R_1\|,\|R_2\|\} \leq \frac{1}{2}$ and the set 
\[
 W:=R(B_Y) \sub B_X
\]
is absolutely convex. We will prove that $W$ is closed in the next step.

\smallskip
{\sc Step~2}. \emph{Every weakly Cauchy sequence in~$W$ converges in norm to a point in~$W$. In particular, 
$W$ is relatively weakly sequentially complete.}
To prove this, let $(\boldsymbol\lambda_k)_{k\in \N}$ be a sequence in~$B_Y$ such that
$(R(\boldsymbol\lambda_k))_{k\in \N}$ is weakly Cauchy in~$X$. Then
$(R_2(\boldsymbol\lambda_k))_{k\in \N}$ is weakly Cauchy in~$Y$. Since $\ell_1$ (and so~$Y$) has the Schur property
(see, e.g., \cite[Theorem~2.3.6]{alb-kal}), there is $y=(y^{(n)})_{n\in \N} \in Y$
such that
\begin{equation}\label{eqn:2nd-coord}
	\lim_{k\to \infty}\big\|R_2(\boldsymbol\lambda_k)-y\big\|_Y=0.
\end{equation}
Define $\lambda^{(n)}:=4^n y^{(n)}\in \ell_1$ for all $n\in \N$. We claim that:
\begin{enumerate}
\item[(a)] $\boldsymbol\lambda:=(\lambda^{(n)})_{n\in\N}$ belongs to~$B_Y$ and so $R(\boldsymbol\lambda)\in W$.
\item[(b)] $\lim_{k\to \infty}\|R(\boldsymbol\lambda_k)-R(\boldsymbol\lambda)\|_X=0$.
\end{enumerate}
Indeed, observe that~\eqref{eqn:2nd-coord} implies that
\begin{equation}\label{eqn:limit-coord}
	\lim_{k\to \infty}\|\lambda_k^{(n)} - \lambda^{(n)}\|_{\ell_1}=0
	\quad
	\text{for all $n\in \N$}.
\end{equation}
Fix $N\in \N$. From~\eqref{eqn:limit-coord} it follows that
$$
	\lim_{k\to \infty} \sum_{n=1}^N\|\lambda_k^{(n)}\|_{\ell_1}=
	\sum_{n=1}^N\|\lambda^{(n)}\|_{\ell_1},
$$
while for each $k\in \N$ we have
$$
	\sum_{n=1}^N\|\lambda_k^{(n)}\|_{\ell_1}
	\leq
	\sum_{n \in \N} \|\lambda_k^{(n)}\|_{\ell_1}=
	\|\boldsymbol\lambda_k\|_Y\leq 1.
$$
Therefore
$$
	\sum_{n=1}^N\|\lambda^{(n)}\|_{\ell_1}\leq 1.
$$
As $N\in \N$ is arbitrary, $\boldsymbol\lambda=(\lambda^{(n)})_{n\in\N}$ belongs to~$B_Y$. By the very definitions, $y=R_2(\boldsymbol\lambda)\in W$
and then~\eqref{eqn:2nd-coord} reads as
$$
	\lim_{k\to \infty}\|R_2(\boldsymbol\lambda_k)-R_2(\boldsymbol\lambda)\|_Y=0.
$$

Now, in order to prove condition~(b) above it only remains to show that
\begin{equation}\label{eqn:1st-coord}
	\lim_{k\to \infty}\|R_1(\boldsymbol\lambda_k)-R_1(\boldsymbol\lambda)\|_Z=0.
\end{equation}
Observe first that if $\boldsymbol\mu=(\mu^{(n)})_{n\in\N} \in B_Y$, then for each $N\in\N$ we have
\begin{multline}\label{eqn:tails}
	\left\|
	\sum_{n>N} \frac{n}{2^n}Q(\mu^{(n)})
	\right\|_Z
	\leq \sum_{n>N} \frac{n}{2^n}\big\|Q(\mu^{(n)})\big\|_Z
	\leq \sum_{n>N} \frac{n}{2^n}\big\|\mu^{(n)}\big\|_{\ell_1}
	\\ \leq
	\frac{N+1}{2^{N+1}} \sum_{n>N} \big\|\mu^{(n)}\big\|_{\ell_1}
	\leq \frac{N+1}{2^{N+1}}.
\end{multline}
Fix $\epsilon>0$. Choose $N\in \N$ large enough such that 
\begin{equation}\label{eqn:choiceN}
	\frac{N+1}{2^{N+1}} \leq \frac{\epsilon}{3}.
\end{equation} 
By~\eqref{eqn:limit-coord}, we have
$$
	\lim_{k\to \infty}\|Q(\lambda_k^{(n)}) - Q(\lambda^{(n)})\|_{Z}=0
	\quad
	\text{for all $n\in \N$}
$$
and so there is $k_0\in \N$ such that
\begin{equation}\label{eqn:Qs}
	\sum_{n=1}^N \frac{n}{2^n}\|Q(\lambda_k^{(n)}) - Q(\lambda^{(n)})\|_{Z} \leq \frac{\epsilon}{3}
	\quad\text{for every $k\geq k_0$}.
\end{equation}
By putting together \eqref{eqn:tails}, \eqref{eqn:choiceN} and~\eqref{eqn:Qs}, we get
\begin{eqnarray*}
	\|R_1(\boldsymbol\lambda_k)-R_1(\boldsymbol\lambda)\|_Z
	& \leq & \sum_{n=1}^N \frac{n}{2^n} \left\|Q(\lambda_k^{(n)})-Q(\lambda^{(n)})\right\|_Z \\
	& + &
	\left\|\sum_{n>N} \frac{n}{2^n} Q(\lambda_k^{(n)})\right\|_Z \ + \ 
	\left\|\sum_{n>N} \frac{n}{2^n} Q(\lambda^{(n)})\right\|_Z \ \leq \ \epsilon
\end{eqnarray*}
for every $k\geq k_0$. This proves~\eqref{eqn:1st-coord}.

\smallskip
Observe that the set $W$ is {\em closed}, because if $(w_k)_{k\in \N}$ is a sequence in~$W$ which is norm convergent to some $w\in X$, then
$(w_k)_{k\in \N}$ is weakly Cauchy and so the previous argument ensures that $w\in W$.

\smallskip
{\sc Step~3}. \emph{$W$ almost absorbs~$C$.} In fact, we will show that
\begin{equation}\label{eqn:absorption}
	C \sub \frac{2^m}{m} W + \frac{1}{m 2^m} B_X
	\quad
	\text{for every $m\in \N$}.
\end{equation}
Indeed, fix $z\in B_Z$ and $m\in \N$. By~\eqref{eqn:Q}, there is $\mu \in B_{\ell_1}$ such that $Q(\mu)=z$.
Let $\boldsymbol\lambda=(\lambda^{(n)})_{n\in \N} \in B_Y$ be defined as $\lambda^{(n)}:=\mu$ if $n=m$ and 
$\lambda^{(n)}:=0$ if $n\neq m$. Then $R(\boldsymbol\lambda)\in W$, with
$$
 R_1(\boldsymbol\lambda)
 =
 \frac{m}{2^{m}}\, z
\qquad\text{and} 
\qquad
 R_2(\boldsymbol\lambda)=(0,\ldots,0,\underbrace{4^{-m}\mu}_{\text{$m$th term}},0,\ldots).
$$
Therefore
$$
	\Big\|(z,0)-\frac{2^m}{m}R(\boldsymbol\lambda)\Big\|_X=
	\Big\|(0,\ldots,0,\underbrace{\frac{1}{m2^{m}}}_{\text{$m$th term}}\mu,0,\ldots)\Big\|_Y\leq
	\frac{1}{m2^{m}}
$$
and so $(z,0) \in \frac{2^m}{m} W + \frac{1}{m 2^m} B_X$. This proves~\eqref{eqn:absorption}.

\smallskip
{\sc Step~4}. \emph{$X_W$ contains an isomorphic copy of~$Z$.}
Indeed, by~\eqref{eqn:absorption}, we have
$$
	\|(z,0)\|_{W,n}\leq \frac{1}{n}
	\qquad
	\text{for all $z\in B_Z$ and $n\in \N$.}
$$
Fix an arbitrary $z\in Z$. 
A homogeneity argument yields
$\|(z,0)\|_{W,n}\leq \frac{1}{n}\|z\|_Z$ for all $n\in \N$.
Since the series $\sum_{n\in \N}\frac{1}{n^2}$ converges, with sum $K:=\frac{\pi^2}{6}$, we 
conclude that $(z,0)\in X_W$, with 
$$
	\|(z,0)\|_{X_W}\leq \sqrt{K} \|z\|_Z.
$$
Therefore, we can define an operator 
$$
	\iota: Z \to X_W,
	\qquad
	\iota(z):=(z,0)
	\quad\text{for all $z\in Z$}.
$$
Finally, observe that $\iota$ is an isomorphic embedding, because
$$
	\|z\|_Z=\|(z,0)\|_X \leq \|J_W\| \|(z,0)\|_{X_W}=\|J_W\|\|\iota(z)\|_{X_W}
$$ 
for all $z\in Z$. The proof is complete.
\end{proof}

Since $c_0$ is separable but fails to be weakly sequentially complete, from Theorem~\ref{theo:RWSC-general}
we get the following:

\begin{cor}\label{cor:RWSC-c0}
Let $X:=c_0\oplus_\infty \ell_1$. Then there exist two closed, absolutely convex sets $C,W\sub B_X$ such that:
\begin{enumerate}
\item[(i)] $C$ is not relatively weakly sequentially complete.
\item[(ii)] $W$ is relatively weakly sequentially complete.
\item[(iii)] $W$ almost absorbs~$C$. 
\item[(iv)] The DFJP space $X_W$ contains an isomorphic copy of~$c_0$.
\end{enumerate}
\end{cor}

\section{WUC-complete sets}\label{section:WUC}

The following elementary example gives a negative answer to Question~\ref{question:Neidinger1} for the property of being
WUC-complete.

\begin{exa}\label{exa:WUC-c0}
Let $(e_n)_{n\in \N}$ be the usual basis of~$X:=c_0$ and consider the sets 
$$
	C:=\{e_n:n\geq 2\}
	\qquad\text{and}\qquad
	D:=\{me_n+e_1:\, m,n\in \N, \, n\geq 2\}.
$$
Then $D$ is WUC-complete and almost absorbs~$C$, which is not WUC-complete.
\end{exa}
\begin{proof}
The series $\sum_{k\geq 2} e_k$ is weakly unconditionally convergent, but it
is not unconditionally convergent in~$c_0$. Hence, $C$ is not WUC-complete.

The set $D$ is WUC-complete in a trivial way because there is no weakly unconditionally convergent series
with all its terms in~$D$. Indeed, if $(x_k)_{k\in \N}$ is a sequence in~$D$ and $e_1^*\in B_{c_0^*}=B_{\ell_1}$ is 
the first coordinate functional, then $e_1^*(x_k)=1$ for all $k\in \N$ and so
$\sum_{k\in \N} |e_1^*(x_k)|=\infty$.

To prove that  $D$ almost absorbs~$C$, fix $\epsilon>0$. Choose $m\in \N$ large enough such that $\frac{1}{m}\leq \epsilon$. Then 
$C \sub \frac{1}{m}D+\epsilon B_X$. Indeed, for each $n\in \N$ with $n\geq 2$ we have
\[
 e_n=\left(e_n+\frac1{m}e_1\right)-\frac{1}{m}e_1
 =\frac1{m}\bigl(me_n+e_1\bigr)-\frac{1}{m}e_1 \in \frac{1}{m}D+\epsilon B_X.
\]
The proof is complete.
\end{proof}

Our next goal is to answer Question~\ref{question:Neidinger3} affirmatively, see
Theorem~\ref{theo:WUC-DFJP} below. To this end, we need a couple of auxiliary results.

\begin{lem}\label{lem:wuc}
Let $X$ be a Banach space, let $(x_n)_{n\in \N}$ be a sequence in~$X$ and let $(k_n)_{n\in \N}$ be a sequence in~$\N$. If the series
$\sum_{n\in \N}k_n x_n$ is weakly unconditionally convergent, then the series
$$
 \underbrace{x_1+\ldots+x_1}_{k_1\text{ terms}}
 +\underbrace{x_2+\ldots+x_2}_{k_2\text{ terms}}+\ldots
$$
is weakly unconditionally convergent.
\end{lem}
\begin{proof}
Fix $x^*\in X^*$. Then $M_{x^*}:=\sum_{n\in \N}k_n|x^*(x_n)|=\sum_{n\in \N}|x^*(k_n x_n)|<\infty$.
Now, the series of non-negative real numbers
$$
 \underbrace{|x^*(x_1)|+\ldots+|x^*(x_1)|}_{k_1\text{ terms}}
 +\underbrace{|x^*(x_2)|+\ldots+|x^*(x_2)|}_{k_2\text{ terms}}+\ldots
$$
is convergent, because its partial sums are bounded above by~$M_{x^*}$.
\end{proof}

\begin{theo}\label{theo:balanced}
Let $X$ be a Banach space and let $C,D \sub X$ be two sets such that $D$ almost absorbs~$C$. If $D$ is balanced and WUC-complete, then $C$ is WUC-complete.
\end{theo}
\begin{proof}
Let $\sum_{n\in \N} x_n$ be a weakly unconditionally convergent series
with $x_n\in C$ for all $n\in \N$. 
Let $(\varepsilon_n)_{n\in \N}$ be a sequence of positive real numbers such that
$\sum_{n\in \N}\varepsilon_n<\infty$. For each $n\in \N$ there is $t_n>0$ such that 
\[
 C\subseteq t_n D +\varepsilon_nB_X.
\]
Choose $k_n\in \N$ with $k_n\geq t_n$. Since $D$ is balanced, we have
$t_n D\subseteq k_nD$ and so
\[
 C\subseteq k_n D +\varepsilon_nB_X.
\]
Hence there exist $y_n\in D$ and $z_n\in X$ with $\|z_n\|_X\leq \epsilon_n$ such that
\begin{equation}\label{eqn:dec}
	x_n=k_ny_n+z_n.
\end{equation}

Since $\sum_{n\in \N} x_n$ is weakly unconditionally convergent and $\sum_{n\in \N} z_n$ is absolutely convergent,
equality~\eqref{eqn:dec} allows us to conclude that the series $\sum_{n\in \N} k_n y_n$ is weakly unconditionally convergent. 
By Lemma~\ref{lem:wuc}, the series (with terms in~$D$)
\begin{equation}\label{eq:expanded}
 \underbrace{y_1+\ldots+y_1}_{k_1\text{ terms}}
 +\underbrace{y_2+\ldots+y_2}_{k_2\text{ terms}}+\ldots
\end{equation} 
is weakly unconditionally convergent. The WUC-completeness of~$D$
ensures that the series~\eqref{eq:expanded} is unconditionally convergent.
Grouping its terms into the displayed finite consecutive groups shows that the series
\[
 \sum_{n\in \N} k_n y_n
\]
is unconditionally convergent too. This fact, the absolute convergence of $\sum_{n\in \N}z_n$ and~\eqref{eqn:dec} 
imply that $\sum_{n\in \N}x_n$ is unconditionally convergent.
\end{proof}

\begin{theo}\label{theo:WUC-DFJP}
Let $X$ be a Banach space and let $W \sub X$ be a bounded and absolutely convex (non-empty) set. If $W$ is WUC-complete, then 
the DFJP space $X_W$ contains no isomorphic copy of~$c_0$.
\end{theo}
\begin{proof}
The WUC-complete set $W$ is balanced and almost absorbs $J_W(B_{X_W})$. By Theorem~\ref{theo:balanced},
the set $J_W(B_{X_W})$ is WUC-complete as well. Since $J_W$ is Tauberian, we can apply Theorem~\ref{theo:Neidinger}(ii)
to deduce that $B_{X_W}$ is WUC-complete. This is equivalent 
to the fact that the space $X_W$ contains no isomorphic copy of~$c_0$
(see, e.g., \cite[Theorem~2.4.11]{alb-kal}). 
\end{proof}

\begin{cor}\label{cor:WUC-operator}
Let $T:X\to Y$ be an operator between Banach spaces. If $T(B_X)$ is WUC-complete, then $T$ factors through a Banach space
not containing isomorphic copies of~$c_0$.
\end{cor}

\section{Further remarks}\label{section:remarks}

Throughout this section $(e_n)_{n\in \N}$ and $(e_n^*)_{n\in \N}$ are the usual bases of~$c_0$
and~$\ell_1$, respectively, and we write
\[
    s_n:=\sum_{k=1}^n e_k \in c_0
    \quad\text{for all $n\in \N$}.
\]

The following example shows that the property of being relatively weakly sequentially 
complete is not preserved by taking convex hulls.  

\begin{exa}\label{prop:convex-hull-not-rwsc}
There exists a bounded, relatively weakly sequentially complete subset $A$ of~$c_0\oplus_\infty \ell_1$ such
that $\operatorname{conv}(A)$ is not relatively weakly sequentially complete.
\end{exa}
\begin{proof}
Write $X:=c_0\oplus_\infty \ell_1$ and consider the bounded set
\[
    A=\bigl\{(s_n,\sigma e_n^*) : \, n\in\mathbb N, \, \sigma\in \{-1,1\} \bigr\}\subseteq X.
\]

We first prove that $A$ is relatively weakly sequentially complete.  Let $(x_k)_{k\in\N}$ be a weakly Cauchy sequence in~$A$.  For each $k\in \N$, write
$$
    x_k=(s_{n_k},\sigma_k e^*_{n_k})
$$
for some $n_k\in\mathbb N$ and $\sigma_k\in\{-1,1\}$. Since $(\sigma_k e^*_{n_k})_{k\in \N}$ is 
weakly Cauchy in~$\ell_1$ and this space has the Schur property (see, e.g., \cite[Theorem~2.3.6]{alb-kal}),
the sequence $(\sigma_k e_{n_k}^*)_{k\in \N}$ is norm convergent. 
But $\|e^*_n\pm e^*_m\|_{\ell_1}=2$ whenever $n\neq m$, so
both $(n_k)_{k\in \N}$ and $(\sigma_k)_{k\in \N}$ are eventually
constant. Hence $(x_k)_{k\in \N}$ 
itself is eventually constant and therefore it is norm convergent.

For each $n\in\mathbb N$ we have
\[
   (s_n,0)=\frac12(s_n,e_n^*)+\frac12(s_n,-e_n^*)
   \in\operatorname{conv}(A).
\]
Since $(s_n)_{n\in \N}$ is weakly Cauchy but not weakly convergent in~$c_0$, the
sequence $((s_n,0))_{n\in \N}$ is weakly Cauchy but not weakly convergent in~$X$.
Thus $\operatorname{conv}(A)$ is not relatively weakly sequentially complete.
\end{proof}

Given a Banach space~$X$, the {\em balanced hull} of a set $D \sub X$ is the smallest balanced subset of~$X$
containing~$D$, that is,
\[
    {\rm bal}(D):=\{\lambda x: \, x\in D,\ |\lambda|\leq 1\}.
\]

\begin{exa}\label{exa:bal-RWSC-c0}
The set
\[
    D:=\left\{ns_n: \, n\in\N\right\} \sub c_0
\]
is relatively weakly sequentially complete, whereas ${\rm bal}(D)$ is not.
\end{exa}
\begin{proof}
Let $(x_k)_{k\in \N}$ be a weakly Cauchy sequence in~$D$. For each $k\in \N$, write
$x_k=n_k s_{n_k}$ for some $n_k\in \N$. Since the sequence of scalars $(e_1^*(x_k))_{k\in \N}$ is convergent
and $e_1^*(x_k)=n_k$ for all $k\in \N$, the sequence $(n_k)_{k\in \N}$ is eventually constant.
Hence $(x_k)_{k\in \N}$ is eventually constant
and so norm convergent. This proves that $D$ is relatively weakly sequentially complete.

On the other hand, since 
\[
    s_n=\frac{1}{n}(n s_n)\in{\rm bal}(D)
    \quad\text{for every $n\in\N$},
\]  
the set ${\rm bal}(D)$ is not relatively weakly sequentially complete.
\end{proof}

The preceding example is necessarily unbounded, in view of the following:

\begin{pro}\label{pro:RWUC-balanced}
Let $D$ be a bounded subset of a Banach space~$X$. If $D$ is relatively weakly sequentially complete, then
${\rm  bal}(D)$ is relatively weakly sequentially complete.
\end{pro}
\begin{proof}
Let $(z_k)_{k\in \N}$ be a weakly Cauchy sequence in ${\rm bal}(D)$. In order to prove that
$(z_k)_{k\in \N}$ is weakly convergent it suffices to show that it admits a weakly convergent subsequence.
For each $k\in \N$ we write 
$$
	z_k=\lambda_k x_k
$$ 
for some $x_k\in D$ and $|\lambda_k|\leq 1$.
Let $(k_j)_{j\in \N}$ be a strictly increasing sequence 
in~$\N$ such that $(\lambda_{k_j})_{j\in \N}$ converges to some scalar~$\lambda$.

We distinguish two cases. If $\lambda=0$, then the boundedness of~$D$ allows us to conclude 
that the subsequence $(z_{k_j})_{j\in \N}$ converges in norm to~$0$. 

Suppose now that $\lambda\neq 0$. Then there is $j_0\in \N$ such that 
\[
    \lambda_{k_j}\neq 0 \quad \text{and}\quad x_{k_j}=\frac{1}{\lambda_{k_j}}z_{k_j}
    \qquad
    \text{for every $j\geq j_0$}.
\]
Since $\lim_{j\to \infty} \frac{1}{\lambda_{k_j}}=\frac{1}{\lambda}$ and
$(z_{k_j})_{j\in \N}$ is weakly Cauchy,
the sequence $(x_{k_j})_{j\in \N}$ is weakly Cauchy as well. Since $x_{k_j}\in D$ for all $j\in \N$ and
$D$ is relatively weakly sequentially complete, $(x_{k_j})_{j\in \N}$ is weakly convergent to some $x\in X$.
It follows that the subsequence $(z_{k_j})_{j\in \N}$ is weakly convergent to~$\lambda x$.
The proof is complete.
\end{proof}

The following example shows that WUC-completeness is not preserved under convex hulls.

\begin{exa}\label{exa:WUC-convex}
The set 
$$
	A:=\big\{e_n+\sigma e_1:\, n\geq 2, \, \sigma\in\{-1,1\}\big\} \sub c_0 
$$
is bounded and WUC-complete, but $\operatorname{conv}(A)$ is not WUC-complete.
\end{exa}
\begin{proof}
On the one hand, $A$ is WUC-complete because there is no weakly unconditionally convergent series with all its terms in~$A$
(bear in mind that $|e_1^*(x)|=1$ for every $x\in A$). On the other hand, for each $n\in \N$ with $n\geq 2$ we have
$$
	e_n=\frac12 \big(e_n+ e_1\big) + \frac12 \big(e_n-e_1\big) \in {\rm conv}(A).
$$
Since the series $\sum_{n\geq 2} e_n$ is weakly unconditionally convergent but not unconditionally convergent in~$c_0$,
we conclude that $\operatorname{conv}(A)$ is not WUC-complete.
\end{proof}

\begin{rem}\label{WUC-balanced}
\rm The property of being WUC-complete is not preserved under balanced hulls either. To see
this, combine Example~\ref{exa:WUC-c0} and Theorem~\ref{theo:balanced}.
\end{rem}

\begin{rem}\label{rem:spaces}
\rm Every weakly sequentially complete Banach space contains no isomorphic copy of~$c_0$. In general, the analogous statement
for the corresponding properties of sets is not true. For instance, the set~$W$ of Corollary~\ref{cor:RWSC-c0} is relatively weakly sequentially complete
but is not WUC-complete, by Theorem~\ref{theo:WUC-DFJP}.
\end{rem}

\subsection*{Acknowledgements} The author would like to thank Prof. Manuel Gonz\'{a}lez for providing him a copy of
Neidinger's Ph.D. dissertation.

\subsection*{Funding Statement}
The research was supported by grants PID2021-122126NB-C32 
(funded by MCIN/AEI/10.13039/501100011033 and ``ERDF A way of making Europe'', EU) and 
21955/PI/22 (funded by {\em Fundaci\'on S\'eneca - ACyT Regi\'{o}n de Murcia}).

\subsection*{Statement on AI use}
During the preparation of this paper, the author used Microsoft Copilot to explore possible approaches to some arguments and to improve the exposition. 
All mathematical arguments were critically reviewed and independently verified by the author, and all citations and uses of external results 
were checked against the cited sources. The author made all final decisions concerning the mathematical content and 
presentation and assumes full responsibility for the originality, correctness, and integrity of the paper.


\bibliographystyle{amsplain}

\end{document}